\documentclass[11pt,a4paper,reqno]{amsart}
\usepackage[T1]{fontenc}
\usepackage[utf8]{inputenc}
\usepackage{lmodern}
\usepackage{amsmath,amssymb,amsfonts,mathrsfs,amsthm}
\usepackage{mathtools}
\usepackage{enumitem}
\usepackage{booktabs}
\usepackage{tikz}
\usepackage{tikz-cd}
\usetikzlibrary{arrows.meta,positioning,fit}
\usepackage[colorlinks=true,linkcolor=blue,citecolor=blue,urlcolor=blue]{hyperref}
\usepackage[margin=27mm]{geometry}
\usepackage{microtype}
\usepackage{graphicx}
\usepackage[all]{xy}

\numberwithin{equation}{section}

\newtheorem{theorem}{Theorem}[section]
\newtheorem{lemma}[theorem]{Lemma}
\newtheorem{proposition}[theorem]{Proposition}

\theoremstyle{definition}

\theoremstyle{remark}

 \usepackage{todonotes}
\newcommand{\Alb}{\mathrm{Alb}}

\newcommand{\id}{\mathrm{id}}
\newcommand{\im}{\mathrm{Im}}

\newcommand{\Pic}{\mathrm{Pic}}

\newcommand{\supp}{\mathrm{supp}}
\newcommand{\Sym}{\mathrm{Sym}}

\newcommand{\rk}{\mathrm{rk}}
\newcommand{\Gr}{\mathrm{Gr}}
\newcommand{\ddim}{\mathrm{dim}}
\newcommand{\codim}{\mathrm{codim}}

\newcommand{\coker}{\mathrm{coker}}

\newcommand{\CHM}{\mathrm{\CHM}}

\newcommand{\II}{\mathcal I}

\newcommand{\reg}{\mathrm{reg}}
\newcommand{\dd}{\mathrm d}
\newcommand{\dA}{d_A}
\newcommand{\bir}{\dashrightarrow}
\DeclareMathOperator{\Sing}{Sing}
\DeclareMathOperator{\Bl}{Bl}
\DeclareMathOperator{\Proj}{Proj}

\newcommand{\step}[2]{\par\smallskip\noindent\textit{Step #1. #2.}\enspace}

\usepackage[
urlcolor=blue,
colorlinks=true,
linkcolor=blue,
citecolor=blue,
]{hyperref}

\newcommand{\QQ}{\mathbb{Q}}

\newcommand{\ZZ}{\mathbb{Z}}
\newcommand{\PP}{\mathbb{P}}

\newcommand{\cF}{\mathcal{F}}

\newcommand{\cI}{\mathcal{I}}
\newcommand{\cJ}{\mathcal{J}}

\newcommand{\cO}{\mathcal{O}}

\begin{document}
\title{A Severi type inequality for surfaces with birational Albanese morphism}
\author{Jiabin Du}
\address{Chern Institute of Mathematics and LPMC\\ Nankai University\\Tianjin 300071\\ China}
\email{jiabin.du@nankai.edu.cn}
\author{Songbo Ling}
\address{School of Mathematics\\ Shandong University\\ Jinan 250100\\  China}
\email{lingsongbo@sdu.edu.cn}
\date{\today}

\begin{abstract}
Let $S$ be a minimal surface of general type whose Albanese morphism is
birational onto its image. We prove that
$K_S^2\geq 6\chi(\mathcal{O}_S)+2q(S)-6$. For $q(S)=3$, equality holds if and only if the Albanese
image is normal with at most rational double points. For $q(S)\geq 4$, equality
holds if and only if $S$ is the product of two curves of genera $2$
and $q(S)-2$. 
\end{abstract}
\maketitle
%\vspace*{6pt}
%\tableofcontents  % for this guide only.
% A table of contents should normally not be included

\section{Introduction}

We work over the complex numbers throughout this paper. Let $S$ be a
smooth minimal projective surface of general type. We write
\[
 q:=q(S)=h^0(S,\Omega^1_S),\qquad p_g:=h^0(S,K_S),\qquad
 \chi:=\chi(\cO_S)=1-q+p_g.
\]
Let $a\colon S\to A:=\Alb(S)$ be the Albanese morphism and put $Y=a(S)$.
If $\dim Y=2$, the Severi inequality gives $K_S^2\geq 4\chi$
\cite{Ma03,Pa05}. This equality  holds if and only if the canonical model of $S$ is a
double cover of an abelian surface \cite{BPS16,LZ19}.

If we assume  that the Albanese morphism is birational
onto its image $Y$, Reid  \cite[Conjecture~R.3]{Rei79} conjectured that a stronger inequality $K_S^2\geq 6\chi$ holds. 
Catanese \cite[Theorem~D]{Cat84} proved this conjecture under the assumption that
  the exterior product of two holomorphic one-forms defines a reduced
irreducible canonical curve; while Mendes Lopes and Pardini \cite[Theorem~1.3\,(ii)]{MLP11} proved that
$K_S^2\geq6\chi+2q-8$ when $K_S$ is ample, $S$ has no irrational pencil
and $a$ is unramified in codimension one.

Recently, Barja, Pardini and Stoppino \cite[Corollary~6.12\,(ii)]{BPS20} proved
 $K_S^2\geq 5\chi$ (this is also proved independently by Hu and Zhang \cite[Theorem~3.9]{HZ22})  and asked whether $K_S^2\geq 6\chi$ holds
\cite[Question~7.13]{BPS20}. Afterward, Jiang \cite[Proposition~2.12]{Ji23}  
proved that $K_S^2\geq 5\chi+1$.  We also refer to
\cite{LZ19,En22} for related results.

Our main theorem proves a sharp Severi type inequality and characterizes the   equality case. This gives a positive answer to the conjecture of Reid \cite[Conjecture~R.3]{Rei79}    and   the  question
of Barja, Pardini and Stoppino   \cite[Question~7.13]{BPS20}.    

\begin{theorem}\label{main}
Let $S$ be a smooth minimal projective surface of general type. Assume that the Albanese
morphism $a$ is birational onto its image $Y$. Then
\begin{equation*}
    K_S^2\geq 6\chi(\cO_S)+2q(S)-6.
\end{equation*}
Equality holds if and only if one of the following occurs.
\begin{enumerate}[label=\textup{(\roman*)},leftmargin=*,nosep]
\item $q(S)=3$ and $Y$ is normal with at most rational double points.
In this case $Y$ is the canonical model of $S$.
\item $q(S)\geq4$ and $S\simeq C_1\times C_2$, where $C_1,C_2$ are
smooth curves of genera $2$ and $q(S)-2$, respectively.
\end{enumerate}
\end{theorem}

Here $q\geq3$, since otherwise $S$ would be birational to an abelian
surface. Smooth ample divisors in abelian threefolds and the products
in (ii) show that the bound is sharp for every $q$.

\subsection*{Outline of the proof}
By Noether's formula, $2(K_S^2-6\chi)=K_S^2-c_2(S)$. Let $X$ be the
normalization of $Y$ and $X\to\PP^2$ the map induced by a general
projection of $Y$. In the double point formula we bound the local
contribution from below by specialization and normalized blow-ups.
On the surface of ordered pairs of distinct sheets, the difference
morphism to $A$ allows us to estimate the self-intersection of the
diagonal divisor by counting tangent directions. Applying these estimates to the Albanese
covers and passing to the limit as in \cite{Pa05}, we obtain
\eqref{ineq:basic}. In particular, $K_S^2\geq6\chi$.

If $q=3$ and $K_S^2=6\chi$, then $X$ has at most rational double
points. For the induced morphism $\iota\colon X\to A$, a local
estimate gives $\dim\ker\dd\iota_x\leq1$ for every $x\in X$. Using
a connected canonical divisor, we show that $\dd\iota$ is everywhere
injective. It follows from Debarre's theorem and the universal
property of the Albanese variety that $\iota$ is an embedding.

Suppose $q\geq4$. If $S$ fibres over a curve $B$ of genus at least
two, we replace $\PP^2$ by $B\times\PP^1$ and obtain
$K_S^2-6\chi\geq2(q-3)$. Equality gives the product in (ii) by
Beauville's lemma. If there is no such fibration, we argue by
contradiction. Assuming $K_S^2-6\chi\leq2(q-3)$, we compare the
cotangent and Gauss images as in \cite{MLP11}. Using the trace of
two-forms, we show that the Gauss image parametrizes the secants of
a twisted cubic. Ordering the endpoints gives
$S\simeq C^{(2)}$ with $q=g(C)=4$, whence $K_S^2=21>20$, a contradiction.

\section{The diagonal of a finite morphism}
Let $f\colon X\to Y$ be a finite surjective morphism of degree $d$ between projective surfaces, with $X$ normal and $Y$ smooth. Let $\pi\colon S\to X$ be the minimal resolution of $X$ and put $\widetilde{f}=f\circ\pi\colon S\to Y$.

\subsection{Ordered pairs and the diagonal divisor}
Let $U\subseteq Y$ be the largest open subset over which $f$ is \'etale and put $X_U=f^{-1}(U)$. Define
\begin{equation*}
    P_f^{\circ}\coloneqq (X_{U}\times_{U}X_{U})-\Delta_U, \quad Q_f=(\overline{P_{f}^{\circ}})_{\text{red}}, \quad P_f=Q_{f}^{\nu}
\end{equation*}
where the closure is taken in $ X\times_{Y}X$ and $\nu$ denotes normalization. Let  $\rho=(p_1,p_2)\colon P_f\to X\times_{Y}X$ the natural map and  set $g_{f}=f\circ p_i$.

The scheme-theoretic inverse image $Z$ of the diagonal $\Delta_X\subset  X\times_{Y}X$ has ideal sheaf 
\begin{equation*}
    \mathcal{J}_{f}\coloneqq \mathcal{I}_{\Delta_{X}} \cO_{P_{f}}=\im(\rho^{\ast}\mathcal{I}_{\Delta_{X}}\to \cO_{P_{f}}).
\end{equation*}
At the generic point $\eta_C$ of each prime divisor $C\subset P_f$, the local ring $\cO_{P_f,\eta_C}$ is a discrete valuation ring, say with a uniformizer $t_{C}$, we can write $(\cJ_{f})_{\eta_{C}}=(t_C^{m_C})$ for some integer $m_C\geq 0$. The diagonal divisor $D_f$ is  the effective Weil divisor
\begin{equation*}
    D_f\coloneqq \sum_{C}m_{C}C,\quad m_C=\text{length}_{\cO_{P_f,\eta_C}}(\cO_{P_f}/\cJ_{f})_{\eta_{C}},
\end{equation*}
with $\cO_{P_{f}}(-D_f)=(\cJ_{f})^{\vee\vee}\subset\cO_{P_{f}}$, and $D_f^2=0$ if $d=1$. 

\noindent\emph{Numerical pullback.}
For a Weil divisor $D$ on a normal surface $X$, let $\mu\colon \widetilde{X}\to X$ be a resolution of $X$, Mumford's numerical pullback $\widehat{D}$ is the unique $\QQ$-divisor on $\widetilde{X}$ such that $\mu_{\ast}\widehat{D}=D$ and $\widehat{D}\cdot E=0$ for any $\mu$-exceptional curve $E$ (see \cite[p.~17]{Mum61}). For any $\QQ$-divisor $M$ on $\widetilde{X}$ with $\mu_{\ast}M=D$, the difference $M-\widehat{D}$ is exceptional. By orthogonality and negative-definiteness, one has
\begin{equation}
    M^2=D^2+(M-\widehat{D})^2\leq D^2,
\end{equation}
and the equality holds precisely when $M=\widehat{D}$.

\noindent\emph{The diagonal at points of positive rank.} Set
\begin{equation*}
    X^\circ=\{x\in X_{\mathrm{reg}}\mid \operatorname{rk} df_x\ge 1\},\qquad
\Sigma_f=X\setminus X^\circ,\qquad
Q=Q_f\cap (X^\circ\times_Y X^\circ).
\end{equation*}
We have $X_U\subseteq X^\circ$. The set $\Sigma_f$ is finite, since $X$ has isolated singularities and a curve along which $df$ vanishes would be contracted.

The diagonal ideal on $Q$ is invertible. To see this, let $I$ be the ideal of the diagonal in $X^{\circ}\times_Y X^{\circ}$. By the conormal description of differentials,
\begin{equation*}
    I/I^2\cong \Omega^1_{X^\circ/Y}
=\coker\bigl(f^{\ast}\Omega^1_Y|_{X^\circ}\longrightarrow \Omega^1_{X^\circ}\bigr).
\end{equation*}
The map has rank at least one, so its cokernel is locally cyclic. Hence $I$ is locally principal by Nakayama's lemma. As $Q$ is reduced and no component lies in the diagonal, $I\mathcal O_Q$ defines an effective Cartier divisor. In particular, $\mathcal J_f$ is invertible over $Q$.

\noindent\emph{Ramification.}
At a general ramification point of index $l$, the local analytic form of $f$ is $(u,v)\mapsto (u,v^l)$. On each of the $l-1$ branches $u'=u$, $v'=\zeta v$ with $\zeta^l=1$, $\zeta\neq 1$, the diagonal ideal is generated by $(\zeta-1)v$. Each branch therefore contributes once to $D_f$. Thus $(p_1)_{\ast}D_f=R_f$, the ramification divisor of $f$ on $X$. Since $\pi_{\ast}R_{\widetilde{f}}=R_{f}$, by projection formula, one has
\begin{equation}
    D_f\cdot g_f^{\ast}H=(K_S-\widetilde{f}^{\ast}K_Y)\cdot \widetilde{f}^{\ast}H
\qquad (H\in\Pic Y).
\end{equation}

\subsection{Residual intersection}
Put
\begin{equation}\label{eq:numerical-invariants}
    M(\widetilde{f})=K_S^2-c_2(S)-K_S\cdot\widetilde{f}^{\ast}K_{Y}+dc_2(Y), \Phi(f)=M(\widetilde{f})+D_{f}^2.         
\end{equation}

Let $\beta\colon W=\operatorname{Bl}_{\Delta_S}(S\times S)\to S\times S$ be the blow-up of the diagonal, with  the exceptional divisor $j\colon E=\PP(T_S)\hookrightarrow W$. Write $p\colon E\to S$ for the projection and $\xi=c_1(\cO_E(-E))$.For $g=(\widetilde{f}\times\widetilde{f})\circ\beta\colon W\to Y\times Y$,  define the residual scheme $Z_f$ by
\[
\cI_{g^{-1}(\Delta_Y)}=\cO_W(-E)\cI_{Z_f}.
\]

\begin{lemma}\label{lem:residual-intersection}
    We have $-E^2\cdot [Z_f]=M(\widetilde{f})$. If $X$ is smooth, then $\Phi(f)\geq 0$. Moreover, $\Phi(hf)=\Phi(f)$ for a general linear projection $h\colon Y\to\PP^{2}$ of a fixed  very ample embedding.
\end{lemma}
\begin{proof}

\textbf{Step 1.The residual cycle.}
Off $E$ the fibres of $Z_f\to Y$ are finite except over the finitely many images of the $\pi$-exceptional curves, where they have dimension two. On $E$ the residual equations are the linear parts of the diagonal equations, so $Z_f\cap p^{-1}(s)=\PP(\ker d\widetilde{f}_s)$. The rank-one locus has dimension at most one, and each curve on which $d\widetilde{f}=0$ is contracted. Thus $\dim Z_f\leq 2$, and any two-dimensional component of  $Z_f$ either dominates $Y$ or  maps to a point of $Y$; no such component maps onto a curve. As $Z_f$ is locally cut out by two equations, it has pure codimension two if nonempty. We obtain
\begin{equation*}
   [Z_f]=[P]+\sum_j n_j[V_j],
\end{equation*}
where $P$ is the reduced closure of $P_f^\circ$ in $W$ and the $V_j$ are surfaces over points of $Y$. Indeed, no surface maps onto a curve, and $Z_f$ restricts to $P_f^\circ$ over $U$.

For $d\geq 2$, by Fulton's residual intersection formula \cite[Theorem~1]{Ful78} and $N_{\Delta_Y/(Y\times Y)}\cong T_Y$, we have
\begin{equation*}
   [Z_f]=g^{\ast}[\Delta_Y]-j_{\ast}(\xi-p^{\ast}\widetilde{f}^{\ast}K_Y).
\end{equation*}
As $g\circ j=\Delta_Y\circ\widetilde f\circ p$, self-intersection gives $j^{\ast}g^{\ast}[\Delta_Y]=p^{\ast}\widetilde{f}^{\ast}c_2(T_Y)$. Since $j^{\ast}E=-\xi$, then we get
\begin{equation}
  -E^2\cdot[Z_f]
=\deg_E\bigl(\xi^3-\xi^2p^{\ast}\widetilde f^{\ast}K_Y+\xi p^{\ast}\widetilde f^{\ast}c_2(T_Y)\bigr)
=M(\widetilde{f}).  
\end{equation}
Here the projective bundle formula gives $p_{\ast}\xi=1$, $p_{\ast}\xi^2=K_S$ and $p_{\ast}\xi^3=K_S^2-c_2(S)$. For $d=1$, $f$ is an isomorphism, $Z_f=\varnothing$ and (2.4) holds trivially.

\textbf{Step 2. Comparison with the diagonal divisor.}
Take a common resolution $a\colon R\to P$, $b\colon R\to P_f$, component-wise, and put $\Gamma=a^{\ast}(E|_P)$. Where both entries lie in $X_{\mathrm{reg}}$, $\pi$ is an isomorphism, so $\mathcal O_R(-\Gamma)=\mathcal J_f\mathcal O_R$ by the blow-up construction. Since the $p_i$ are finite, this holds over every codimension-one point of $P_f$. Hence $b_{\ast}\Gamma=D_f$. By the projection formula $E^2\cdot[P]=\Gamma^2$, so (2.1) and (2.4) give
\begin{equation}
    \Phi(f)=-(\Gamma-\widehat D_f)^2-\sum_j n_jE^2\cdot[V_j].
\end{equation}
The first term is nonnegative by (2.1) and is taken to be zero if $P_f=\varnothing$. For smooth $X$ there are no vertical surfaces, so $\Phi(f)\geq 0$.

\textbf{Step 3. Support of the two terms.}
Away from the diagonal both $\Gamma$ and $\widehat D_f$ vanish. Over $Q$, $\mathcal J_f$ is invertible by §2.1, so $\Gamma$ is the ordinary pullback of $D_f$, which agrees there with its numerical pullback. Hence
\[
\operatorname{Supp}(\Gamma-\widehat D_f)\subseteq \bigcup_{x\in\Sigma_f}(\rho\circ b)^{-1}(x,x).
\]
Each $V_j$ maps to a single pair under $\lambda=(\pi\times\pi)\circ \beta$, since $f$ is finite. If $V_j$ meets $E$, this pair is $(x,x)$ with $x$ singular, as $\lambda^{-1}(x,x)\simeq\mathbb P^1$ for smooth $x$. The other $V_j$ are disjoint from $E$ and contribute zero.

\textbf{Step 4. Invariance under projection.}
A general projection $h$ is base point free, finite by ampleness and \'etale at $f(\Sigma_f)$. Put $f'=h\circ f$. At $x\in X^\circ$ of rank $r$, $df'_x=0$ means that both coordinate differentials of $h$ annihilate $\im df_x$. This imposes $2r$ independent conditions since hyperplanes separate first jets. The rank-$r$ locus has dimension at most $r$ for $r=1,2$, so $\Sigma_{f'}=\Sigma_f$ for general $h$.

For $x\in\Sigma_f$ and $y=f(x)$, $h$ is \'etale  at $y$, so
\begin{equation}
   (h\times h)^{-1}(\Delta_{\PP^2})=\Delta_Y\qquad \text{ as schemes near }(y,y),
\end{equation}
since the diagonal of an \'etale morphism is open.

Over the common \'etale locus of $h$ and $f'$ in $\mathbb P^2$, the pairs for $f'$ split according as their $f$-images agree or differ. Taking closures and normalizing gives $P_{f'}=P_f\sqcup P_{\mathrm{new}}$. Both diagonal ideals come from $X\times X$, so $D_{f'}|_{P_f}=D_f$. The closure in $W$ of the original pairs is still $P$, and we use the same resolution. By (2.6), the image of $P_{\mathrm{new}}$ avoids every $(x,x)$ with $x\in\Sigma_f$. The support inclusion for $f'$ thus shows that $P_{\mathrm{new}}$ contributes zero to the first term of (2.5).

Finally, pulling back (2.6) by $g$ and removing $E$ gives $Z_{f'}=Z_f$ near $\lambda^{-1}(x,x)$ for every $x\in\Sigma_f$. Thus the vertical surfaces meeting $E$ coincide with their multiplicities. Both terms of (2.5) are unchanged, so $\Phi(f')=\Phi(f)$.
\end{proof}
\subsection{Specialization}

Let $\pi\colon S\to X$ be the minimal resolution of a normal projective surface $X$. For a finite morphism $f\colon X\to \PP^2$, define $L=f^{\ast}\cO_{\PP^2}(1)$, and let $P_f$ be the normalization of the closure of the ordered pairs of distinct points in a common \'etale fibre. Write $D_f$ for the divisorial part of $\cI_{\Delta_X}\cO_{P_f}$ and $H$ for the pullback of a line to $P_f$ and $d=L^2$. Then $H^2=d(d-1), D_f\cdot H=K_S\cdot \pi^{\ast}L+3d$ and $\Phi(f)=K_S^2-c_2(S)+3K_S\cdot \pi^{\ast}L+3d+D_f^2$.
\begin{lemma}\label{lem:specialization}
Let $\cF\colon X\times T\to \PP^2\times T$ be a finite morphism over a smooth irreducible pointed curve $(T,0)$, with fibre maps $f_t$. Suppose $f_t^{\ast}\cO_{\PP^2}(1)\cong L$ for a fixed line bundle $L$ and every $t\in T$. Then, for very general $t\in T$,
\[
D_{f_0}^2\geq D_{f_t}^2
\qquad\text{and}\qquad
\Phi(f_0)\geq \Phi(f_t).
\]
\end{lemma}

\begin{proof}
Write $P_s=P_{f_s}$ and $D_s=D_{f_s}$. We may assume $d\geq 2$. By the formulas above, it suffices to show $(D_0+kH)^2\geq (D_t+kH)^2$ for one  $k\gg 0$.

Applying the construction of $P_{\cF}$ to $\cF$, we obtain a normal threefold $Y$ finite over $\PP^2\times T$. Each component of $Y$ dominates the smooth curve $T$, so $Y$ is flat over $T$. Since $\cF$ is flat, $Y_s$ parametrizes distinct ordered pairs over the \'etale locus of $f_s$. Every component of $Y_s$ dominates $\PP^2$, so $Y_s$ is generically reduced. As a Cartier divisor on $Y$ it has no embedded components. Hence $Y_s$ is reduced with normalization $P_s$. So $Y_s=P_s$ for general $s$.

Put $\cI=\cI_{\Delta_X}\cO_Y$. For $j,k\geq 1$ we have
\[
V_s\coloneqq \operatorname{Hom}_{Y_s}\bigl(\cI^j|_{Y_s},\cO_{Y_s}(jkH)\bigr)
\hookrightarrow
W_s\coloneqq H^0\bigl(P_s,\cO_{P_s}(j(D_s+kH))\bigr).
\]
Indeed, since $Y_s$ is reduced, a homomorphism is determined off the diagonal, where it is multiplication by a section $u$ of $\cO_{Y_s}(jh+kH)$. The regularity of $u\cI^j$ bounds the poles of $u$ on $P_s$ by $jD_s$. If $Y_s$ is normal, this bound suffices by the codimension-one criterion for regularity, so $V_s=W_s$.

For fixed $j,k$, $\dim V_s$ is upper semicontinuous. Indeed, locally over $T$ present $\cI^j$ by sums of sufficiently negative twists of $\cO_Y$. Cohomology and base change then identify $V_s$ with the kernel of a matrix evaluated at $s$. Excluding a finite set for each pair $(j,k)$, we obtain for very general $t\in T$
\[
\dim W_0\geq \dim V_0\geq \dim V_t=\dim W_t
\qquad\text{for all }j,k\geq 1.
\]

For $s=0,t$, let $A_s$ be the numerical pullback of $D_s+kH$ to a resolution $Z_s\to P_s$. Choose $k\gg 0$ so that $A_0$ and $A_t$ are both nef (this is possible since the numerical pullback $\widehat{D_s}$ is effective and orthogonal to exceptional curves).  Thus for sufficiently divisible $j$ we have
\begin{equation*}
  \dim W_s=h^0\bigl(Z_s,\cO_{Z_s}(jA_s)\bigr)
=\frac{1}{2} j^2(D_s+kH)^2+O(j)  
\end{equation*}
by asymptotic Riemann–Roch. Comparing the leading coefficients, we infer that$(D_0+kH)^2\geq (D_t+kH)^2$, as required.

\end{proof}

\section{Contribution of singularities}
Let $f\colon X\to Y$ be a finite surjective morphism of degree $d$ between projective surfaces, with $X$ normal and $Y$ smooth. Let $\pi\colon S\to X$ be the minimal resolution of $X$ and put $\widetilde{f}=f\circ\pi\colon S\to Y$. Recall that 
$M(\widetilde{f})=K_S^2-c_2(S)-K_S\cdot\widetilde{f}^{\ast}K_Y+d c_2(Y)$, and $ \Phi(f)=M(\widetilde{f})+D_f^2$.

We first compute an intersection number used here and in \S 6. Suppose $d\ge 2$. Fix $y\in Y$ and write $X_y=f^{-1}(y)$ for the scheme-theoretic fibre. The local degree at $x\in \operatorname{Supp}X_y$ is $m_x=\operatorname{length}\cO_{X_y,x}$. Since $X$ is Cohen–Macaulay and $Y$ is smooth, $f$ is flat and $\sum_x m_x=d$.

Let $\beta\colon Y'=\operatorname{Bl}_yY\to Y$ be the blow-up at $y$, with exceptional line $L$. Choose a normal projective model $\tau\colon R\to P_f$, birational on each component, on which $q\colon R\dashrightarrow Y'$ becomes a morphism $q$.
\[
\begin{array}{ccc}
R & \xrightarrow{q} & Y'\\
{\scriptstyle \tau}\downarrow && \downarrow{\scriptstyle \beta}\\
P_f & \xrightarrow{g_f} & Y
\end{array}
\]

One may take the normalization of the graph closure. Put $u=(p_1,p_2)\circ\tau$. Each component of $q^*L$ maps by $u$ to one ordered pair in $X_y\times X_y$. For $x\in\operatorname{Supp}X_y$ define
\[
G_x:=\sum_{\substack{\Gamma\subset\operatorname{Supp}(q^*L)\\ u(\Gamma)=(x,x)}}
\operatorname{mult}_{\Gamma}(q^*L)\,\Gamma,
\]
where $\Gamma$ runs over prime divisors. Parts over different pairs are disjoint, so $G_x$ agrees with $q^*L$ near its support. Thus $G_x$ is Cartier and pulls back by the same rule on any higher model. It is $\tau$-exceptional since $(p_1,p_2)$ is finite. For $m=m_x$ we have
\[
q_*G_x=m(m-1)L,\qquad G_x^2=-m(m-1).
\tag{3.1}
\]

Indeed, let $W=(X\times_Y X)\times_Y Y'$ and $\Delta'=X\times_Y Y'\subset W$ be the relative diagonal. For $\theta=(u,q)\colon R\to W$ we have
\[
[W]=[\Delta']+\theta_*[R].
\]
This is the decomposition into equal and distinct pairs over the generic point of $Y'$. It holds globally because $W$ is finite flat over $Y'$. Intersecting with the pullback of $L$ and applying the projection formula gives, as one-cycles on $W\times_{Y'}L$,
\[
[X_y\times X_y\times L]=[\Delta_{X_y}\times L]+\theta_*[q^*L].
\]

Along $\{(x,x)\}\times L$ the product has multiplicity $m^2$ and the diagonal has multiplicity $m$. Thus $q_*G_x=(m^2-m)L$. Disjointness and the projection formula give
\[
G_x^2=q^*L\cdot G_x=L\cdot q_*G_x=m(m-1)L^2=-m(m-1).
\]

\begin{proposition}\label{prop:estimate-Phi-f}
We have $\Phi(f)\geq \frac{2}{3}s(X)$, where $s(X)$ counts the singular points of $X$ that are not rational double points.
\end{proposition}

\begin{proof}
If $X$ is smooth, the assertion follows from Lemma 2.1. By Zariski's theorem, $X$ admits a resolution obtained by repeatedly blowing up a singular point and normalizing. Let $x\in X$ be the first such singular point. We proceed the proof in several steps.

\textbf{Step 1. Choice of projection.} Choose $H$ on $Y$ with $H$ and $f^{\ast}H$  very ample. For a general projection $h\colon Y\to\PP^2$ defined by $H$. By Lemma~\ref{lem:residual-intersection}, $\Phi(h\circ f)=\Phi(f)$. Join the triple defining $f_0=h\circ f$ to a general triple of sections of $f^{\ast}H$ by a pencil. The base point free triples define finite maps $f_t$ by ampleness. By Lemma \ref{lem:specialization}, $\Phi(f_t)\leq \Phi(f_0)$ for very general $t$. The original value of $\Phi$ is at least its value for a very general $f_t$. It suffices to prove the estimate for the member. We replace $f$ by the very general  $f_t$,  write $Y=\PP^2$ and $d$ for its degree.

Put $y=f(x)$ and $m=m_x$, the local degree at $x$. Since $x$ is singular, we have $m\geq 2$. Two general hyperplanes through $x$ cut out $X_y$. Away from $x$ they meet transversely in $r\coloneqq d-m$ smooth points $z_1,\cdots,z_r$ at which $f$ is \'etale.

\textbf{Step 2. Blowing up the fibre.}  Blow up the reduced fibre $\{x,z_1,\cdots,z_r\}$ and normalize to obtain $\sigma\colon X'\to X$. The two hyperplanes have no common zero on the projectivized tangent cone at $x$, which is a curve. Thus they generate $\mathfrak{m}_x\cO_{X'}$ over $x$, and $\mathfrak{m}_{z_j}\cO_{X'}$ over $z_j$ by \'etaleness. Hence $\mathfrak{m}_{y}\cO_{X'}$ is invertible and $f$ lifts to $f'\colon X'\to Y'=\text{Bl}_{y}Y$.
This lift $f'$ is finite. Indeed, the  pencil  on the projectivized tangent cone is finite by the ampleness of $\mathcal O(1)$, normalization is finite, and each exceptional curve $E_j$ over $z_j$ maps isomorphically onto the exceptional line $L\subset Y'$.

\textbf{Step 3. The minimal resolutions.} Let $\pi'\colon S'\to X'$ be the minimal resolution and set $\widetilde{f}'=f'\circ\pi'$. By the minimality of $\pi$, the composite $\rho\colon S'\to X'\to X$ factors through $S$. The morphism $S'\to S$ is a sequence of point blow-ups, say $N$ over $x$ and one over each $z_j$. Write $(\widetilde{f}')^{\ast}L=Z+\sum E_j$, with $Z$ supported over $x$. Each $E_j$ is a $(-1)$-curve meeting neither $Z$ nor the other $E_i$. Since $((\widetilde{f}')^{\ast}L)^2=-d$, we have
\[
\mathfrak m_x\mathcal O_{S'}=\mathcal O_{S'}(-Z),
\qquad
Z^2=-d+r=-m.
\]

\textbf{Step 4. The arithmetic genus of $Z$.} Let $C$ be a general hyperplane section of $X$ through $x$. Since the hyperplanes through $x$ generate $\mathfrak m_x$ locally, their pullbacks form a base point free system after removing $Z$. Thus $\rho^*C=C'+Z$, where $C'$ is smooth by Bertini and contains no exceptional curve. It follows that $\nu=\rho|_{C'}\colon C'\to C$ is the normalization. Its scheme-theoretic fibre $T=C'\cap Z$ over $x$ has length $C'\cdot Z=-Z^2=m$. Since $\mathfrak m_x\mathcal O_T=0$, functions on $C$ restrict to constants on $T$. As $\nu$ is finite, restriction therefore induces a surjection
\[
\nu_*\mathcal O_{C'}/\mathcal O_C \twoheadrightarrow \nu_*\mathcal O_T/\mathbb C_x.
\]
Hence $p_a(C)-p_a(C')=\operatorname{length}(\nu_*\mathcal O_{C'}/\mathcal O_C)\ge m-1$. Moving $C$ in the full linear system away from the images of the exceptional curves gives $p_a(\rho^*C)=p_a(C)$. Taking Euler characteristics in
\[
0\longrightarrow \mathcal O_{C'+Z}\longrightarrow \mathcal O_{C'}\oplus\mathcal O_Z\longrightarrow \mathcal O_T\longrightarrow 0
\]
and using $\chi(\mathcal O_T)=m$, we obtain
\[
p:=p_a(Z)=p_a(C)-p_a(C')-m+1\ge 0.
\]

\textbf{Step 5. Change in $\Phi$.} This gives $K_{S'}\cdot Z=m+2p-2$. Let $G_x$ be the part of $g_{f'}^*L$ over $(x,x)$ as in (3.1). Since $f$ is \'etale at the $z_j$, the other parts lie over distinct pairs and miss $D_{f'}$. Let $F=(\widetilde{f'})^{\ast}L$ and $c=K_{S'}\cdot F=m+2p-2-r$. The blow-up formulas and (2.2) give
\[
M(\widetilde{f})-M(\widetilde{f}')=2(N+r)+c-d=2(N+p-1),
\]
\[
D_{f'}\cdot G_x=D_{f'}\cdot g_f^*L=c+d=2(m-1+p).
\]

Both $D_{f'}-\widehat D_f$ and $G_x$ are exceptional for $\tau\colon P_{f'}\to P_f$, and $\widehat D_f\cdot G_x=0$, here $\widehat{D_f}$ is the numerical pullback under $\tau$. Cauchy–Schwarz for the negative of the intersection form, with (2.1) and (3.1), gives
\[
D_f^2-D_{f'}^2
=-(D_{f'}-\widehat D_f)^2
\ge \frac{(D_{f'}\cdot G_x)^2}{-G_x^2}
=\frac{4(m-1+p)^2}{m(m-1)}
\ge 4-\frac4m.
\]

Consequently
\[
\Phi(f)-\Phi(f')\geq  2(N+p-1)+\frac{4(m-1+p)^2}{m(m-1)}\geq  2(N+p)+2-\frac{4}{m}.
\]
This is nonnegative, and at least $2/3$ unless $m=2$ and $N=p=0$. In this case $Z$ has full exceptional support on the minimal resolution at $x$ and $K_{S'}\cdot Z=0$. By minimality and adjunction its components are $(-2)$-curves, so $x$ is a rational double point \cite[\S4.15 (iii)]{Rei97}.

By Zariski's theorem, blowing up singular points and normalizing after each blow-up resolves $X$ in many steps. The extra blow-ups at the $z_j$ do not affect the singularities. Each of the $s(X)$ points contributes at least $2/3$. Sum the inequalities and apply Lemma 2.1.
\end{proof}

\section{Two estimates on Albanese covers}
Let $S$ be a smooth projective surface of general type with birational Albanese morphism, and $a\colon S \xrightarrow{\pi} X \xrightarrow{\iota} A$ be the Stein factorization of $a$. Then $X$ is the normalization of $Y\coloneqq a(S)$ and $\pi\colon X\to Y$ its minimal resolution. Let  $V=T_0A=H^0(S,\Omega_S^1)^\vee$, identifying tangent spaces by translations, then we have the Gauss map 
\begin{equation*}
    \mathcal{G}\colon S \dashrightarrow \operatorname{Gr}(2,V),\qquad x\longmapsto (\mathrm{d}a)_{x}(T_xS),
\end{equation*}
and the cotangent map 
\begin{equation*}
    \psi\colon \PP(T_S) \dashrightarrow \mathbb{P}(V),\qquad (x,[v])\longmapsto [(\mathrm{d}a)_{x}(v)].
\end{equation*}
Since $Y$ is of general type, its stabilizer is finite. Hence the image of $\mathcal{G}$ is a surface. 

For $q=3$, $\mathcal G$ is dominant and $Y$ is an ample divisor by the stabilizer criterion (see \cite{BL04}). 

For $q\geq 4$, the image of $\psi$ is nondegenerate and is covered by a two-dimensional family of distinct lines. It is thus a threefold, since the plane is the only surface containing such a family of lines;(see \cite[Lemmas~3.1 and 3.3]{MLP11}).

Let $p\colon T\to S$ and $\gamma\colon T\to \mathbb P(V)$ be the maps from a smooth resolution of the graph of $\psi$, unchanged where $a$ is immersive. Put $\xi=c_1\big(\gamma^{\ast}\cO_{\PP(V)}(1)\big)$ and we define 
\begin{equation*}
\delta_{a}=\xi^3=\left\{
\begin{aligned}
&\deg(\gamma)\deg(\gamma(T)) &\text{ if }\dim \gamma(T)=3 \\
&0 &\text{ otherwise. }
\end{aligned}
\right.  
\end{equation*}
In particular, $\delta_{a}=0$ if $q=3$.

\subsection{The difference morphism}
Let $Z=\sum_i n_iC_i>0$ be an effective divisor on a smooth surface $S$ and  $D=\sum_i r_iC_i$ a $\QQ$-divisor supported on $Z$. Then we get
\begin{equation}\label{eq:D-square}
-D^2
=\sum_{i<j}n_in_j\left(\frac{r_i}{n_i}-\frac{r_j}{n_j}\right)^2 C_i\cdot C_j
+\sum_i\frac{r_i^2}{n_i}(-Z\cdot C_i).  
\end{equation}
Then we have the following easy lemma.
\begin{lemma}\label{lem:birational-D2}
Let $f\colon X\to Y$ be a finite surjective morphism from a normal projective surface $X$ to a smooth projective surface $Y$. If $X$ admits a morphism $\mu\colon X\to A$ which is birational onto its image in an abelian variety $A$, then $D_f^2\leq 0$.
\end{lemma}
\begin{proof}
Consider the difference morphism
\begin{equation*}
  d_A\coloneqq\mu p_1-\mu p_2\colon P_f\longrightarrow A.  
\end{equation*}
By the generic injectivity of $\mu$, no component of $P_f$ is mapped to $0$, thus $\supp{D_f}\subseteq d_A^{-1}(0).$

Let $\epsilon\colon \widetilde{P_f}\to P_f$ be a resolution and $\widehat D_f$ the numerical pullback of $D_f$. For a general hyperplane section $H$ of $A$ passing through $0$, write $Z\coloneqq (\delta\mu)^{\ast}H=\sum_i n_iC_i, \widehat{D_f}=\sum_i r_iC_i$.

Since every component of $\widehat{D_f}$ is contracted by $d_{A}\epsilon$, $Z\cdot C_i=0$ (if $r_i\neq 0$) by projection formula. Hence by the equality (\ref{eq:D-square}), we infer that 
\begin{equation*}
  -D_f^2=-\widehat{D_f}^2
=\sum_{i<j}n_in_j\left(\frac{r_i}{n_i}-\frac{r_j}{n_j}\right)^2 C_i\cdot C_j
\geq 0.  
\end{equation*}
\end{proof}

Use the notation of \S 2.1 and \S 4.1. Let $a=\iota\pi\colon S\to A$, $V=T_0A$ and $U=a^{-1}(Y_{\mathrm{reg}})$, identified with its image in $X$. Let $p\colon T\to S$ and $\gamma\colon T\to\mathbb P(V)$ be induced by a smooth resolution of the graph of cotangent map $\psi\colon \PP(T_S) \dashrightarrow \mathbb{P}(V)$, unchanged over $\mathbb P(T_U)$. 

Set $L=a^{\ast}H$,  $\mathcal O_T(\xi)=\gamma^*\mathcal O(1)$ and $\delta_a=\xi^3$. Then we have the following.

\begin{proposition}\label{prop:estimate-Dfsquare}
Let $h\colon A\dashrightarrow \PP^2$ be the rational map defined by three general sections of a very ample divisor $H$ on $A$. Then $-D_{f}^2\geq \delta_{a}+3L^2$.
\end{proposition}

\begin{proof}
We prove $-D_f^2\ge \xi\cdot[\Gamma]\ge \delta_a+3L^2$, where $\Gamma$ is the curve of kernel directions.

\textbf{Step 1. The kernel directions.} Three general sections have no common zero on $Y$, and $f^*\mathcal O(1)\simeq \iota^*\mathcal O_A(H)$ is ample. Hence $f$ is finite. Set $\phi=f\circ\pi$, $b=a\circ p$, and let $\Gamma$ be the zero scheme of the composition
\[
\mathcal O_T(-\xi)\hookrightarrow V\otimes\mathcal O_T\simeq b^*T_A
\xrightarrow{b^*dh} (\phi\circ p)^*T_{\mathbb P^2}.
\]

For a fixed $r$-plane $E\subset T_yA$, the condition $dh_y|_E=0$ imposes $2r$ independent conditions. Indeed, writing $h=[s_0:s_1:s_2]$ and fixing $s_0(y)\neq 0$, the differentials of $s_1/s_0$ and $s_2/s_0$ vary independently in $T_y^*A$ since $H$ separates first jets.

For fixed $t$, membership in $\Gamma$ requires $dh_{b(t)}$ to vanish on the line represented by $\gamma(t)$. Subtracting these two conditions from the dimensions of $T$ and $T\setminus\mathbb P(T_U)$ gives, by incidence,
\[
\dim\Gamma\le 3-2=1,
\qquad
\dim(\Gamma\setminus\mathbb P(T_U))\le 2-2=0.
\]

For fixed $s\in U$, the condition $d\phi_s=0$ requires vanishing on the plane $da_s(T_sS)$. This imposes four conditions, so $\dim U=2$ implies that $d\phi$ has rank at least one throughout $U$ for general $h$.

Since $\dim\Gamma\le 1$, the zero locus formula and the Euler sequence give
\[
[\Gamma]=c_2\bigl((\phi p)^*T_{\mathbb P^2}\otimes\mathcal O_T(\xi)\bigr)
=\xi^2+3\xi\cdot p^*L+3(p^*L)^2.
\]

As $\gamma$ embeds a general fibre of $p$ as a line, $\xi\cdot(p^*L)^2=L^2$. By nefness of $\xi$ and $p^*L$,
\[
\xi\cdot[\Gamma]
=\delta_a+3\xi^2\cdot p^*L+3L^2
\ge \delta_a+3L^2.
\]

\textbf{Step 2. Comparison with the diagonal.} Over $U$, $p$ identifies $\Gamma\cap\mathbb P(T_U)$ with the ramification scheme $R_f|_U$. Indeed, $\Gamma$ parametrizes lines killed by $d\phi$. At a ramification point $dF$ has rank one, so we can write $\phi(u,v)=(u,g(u,v))$ locally. In the chart $[z:1]$,
\[
d\phi(z,1)=(z,g_u z+g_v),
\qquad
\Gamma=(z=g_v=0),
\qquad
R_f=(g_v=0).
\]

Thus each component $R$ of $R_f$ meeting $U$ lifts to a curve $\Gamma_R$ with the same multiplicity. These account for all components of $\Gamma$ since $\Gamma\setminus\mathbb P(T_U)$ is finite.

Write $Z=\sum_i n_iC_i$ and $\widehat D_f=\sum_i v_iC_i$. By (4.1) and $\mathcal O(-Z)|_{Z_{\mathrm{red}}}=\tau^*\mathcal O(1)$,
\[
-D_f^2\ge \sum_i\frac{v_i^2}{n_i}\deg\bigl((\tau|_{C_i})^*\mathcal O(1)\bigr).
\]

Take the strict transforms $C_i$ of the components of $D_f$ over $R$ and put $d_i=\deg(C_i/R)$. On pairs in the same fibre $u'=u$, so the diagonal ideal is generated by $v-v'$. In coordinates at $0\in A$, dividing $a(u,v)-a(u,v')$ by $v-v'$ and restricting to the diagonal gives $da_v(\partial_v)\neq 0$. Thus $n_i=v_i$ and $\tau$ records the kernel direction $[da_v(\partial_v)]$. Since $\Gamma_R$ is birational to $R$, the induced map $C_i\to\Gamma_R$ has degree $d_i$. By the projection formula on normalizations, the corresponding terms sum to
\[
\sum_R(\ell_R-1)\,\xi\cdot\Gamma_R
=\xi\cdot[\Gamma].
\]
by $(p_1)_*D_f=R_f$ from \S 2.1. All other terms are nonnegative, so $-D_f^2\ge \xi\cdot[\Gamma]$.

\end{proof}

\subsection{Albanese lifting trick}
Use Pardini's Albanese lifting technique. Suppose that $n\geq 2$ is an  integer. Let $a\colon S\to A:=\Alb(S)$ be the Albanese morphism of $S$ and $\mu_n\colon A\to A$ the isogeny induced by multiplication by $n$ . Consider the Cartesian diagram
\begin{displaymath}
\xymatrix{
S_{n}\ar[r]^{\nu_n}\ar[d]_{a_n}&S\ar[d]^{a} \\
A\ar[r]_{\mu_n}&A
}
\end{displaymath}
Let $a=\iota\circ\pi\colon S\to X\to A$ be the Stein factorization of $a$, and $X_n\coloneqq X\times_{A,\mu_n}A$ be the fibred product.
Since $a_{\ast}$ is surjective on the integral first homology, $S_n$ is connected and thus irreducible, so is $X_n$. Moreover, $X_n$ is normal by \'etale base change and $\pi_n\colon S_n\to X_n$ is its minimal resolution. It follows that   $s(X_n)=n^{2q}s(X)$. On the other hand, under the identification $T_{S_{n}}\cong\nu_n^{\ast}T_{S}$, we have $n \text{d}a_{n}=\nu_n^{\ast}(\text{d} a)$. Thus the cotangent map of $a_{n}$ is obtained by base change from the cotangent map of $a$, and it follows that $\delta_{a_{n}}=n^{2q}\delta_{a}$.

 Fix  a symmetric very ample line bundle $H$  on $A$, $L\coloneqq a^{\ast}H$ and $L_n\coloneqq a_n^{\ast}H$. Then it's well-known that $\nu_n^{\ast}L\equiv n^2L_{n}$.
 For the general projection $f_n\colon X_n\to\PP^2$ of Proposition~\ref{prop:estimate-Dfsquare}, by equation~(\ref{eq:numerical-invariants}), we have $\Phi(f_n)=n^{2q}\big(K_S^2-c_2(S)\big)+3K_{S_{n}}\cdot  L_n+3L_n^2+D_{f_{n}}^2$.

 Combining above discussions, Propositions~\ref{prop:estimate-Phi-f} and \ref{prop:estimate-Dfsquare}, we infer that
\begin{equation}\label{ineq:convegent-sequence}
    \frac{2}{3}s(X)\leq\frac{\Phi(f_n)}{n^{2q}}\leq 2(K_S^2-6\chi(\cO_S))-\delta_{a}+\frac{3K_S\cdot L}{n^2}.
\end{equation}
As $n\to+\infty$ in (\ref{ineq:convegent-sequence}), we get the  inequality
\begin{equation}\label{ineq:basic}
    K_S^2-6\chi(\cO_S)\geq \frac{1}{2}\delta_{a}+\frac{1}{3}s(X).
\end{equation}
 For $q=3$, this proves $K_S^2\geq 6\chi(\cO_S)$, and equality holds implies that $X$ has at most rational double points.
\subsection{Surfaces with an irrational pencil}
Recall that an irrational pencil of genus $b$ on the surface $S$ is a surjective morphism with connected
fibres from $S$ onto a smooth projective curve of genus $b\geq 1$.
\begin{proposition}\label{pro-4.3}
    Suppose that $S$ admits an irrational pencil  $f\colon S\to B$ of genus $b\geq 2$ with genus $g$ general fibre. Then we have
    \begin{equation*}
        K_S^2-6\chi(\cO_S)\geq 2(b-1)(g-1)\geq 2(q(S)-3).
    \end{equation*}
    If $K_S^2=6\chi(\cO_S)+2(q(S)-3)$, then $S$ is the product of two smooth curves of genera $2$ and $q(S)-2$.
\end{proposition}
\begin{proof}
Pulling back the Stein factorization of $a$ along the isogeny $\mu_n\colon A\to A$, we have the following commutative diagram
\begin{displaymath}
\xymatrix{
S_{n}\ar[r]_{\pi_n}\ar[d]_{\nu_n}\ar@/^1pc/[rr]^{a_n}&X_n\ar[r]_{\iota_n}\ar[d]^{\sigma_n}&A\ar[d]^{\mu_n} \\
S\ar[r]^{\pi}\ar@/_1pc/[rr]_{a}&X\ar[r]^{\iota}&A
}
\end{displaymath}
Choose and fix an Abel-Jacobi embedding $j\colon B\hookrightarrow JB$. By the universal property of Albanese morphism, there is a morphism $\alpha\colon A\to JB$ with $j\circ f=\alpha\circ a$. It follows that $j\circ f\circ\nu_n=\alpha\circ \mu_n\circ \iota_n\circ \pi_n$. Since $\pi_n$ is surjective, $\alpha\circ \mu_n\circ \iota_n$ has image contained in $j(B)\subset JB$. This induces a morphism $u_n\colon X_n\to B$ with $f\circ\nu_n=u_n\circ \pi_n$. The key point is $a_n\colon S_n\to A$ may contract curves, but $\iota_n\colon X_n\to A$ contracts no curve. So we will work on $X_n$, rather than $S_n$.

\textbf{Step 1. Construction of a finite morphism to $B\times\PP^1$}

We claim that a generic pencil in $|H|$ pulls back via $\iota_n$ to a pencil on $X_n$, which is non-constant on every fibre component of $u_n$. Indeed, let $r=\dim |H|$. For any irreducible fibre component $C$ of $u_n$, consider $\Lambda_C\coloneqq \{D\in |H|: \iota_n(C)\subset D\}$. Since $\iota_n$ is finite and $A$ contains no rational curves, $\codim_{|H|}\Lambda_C=\dim\langle\iota_n(C)\rangle+1\geq 3$. On the other hand, let $w_n\colon X_n\to B_n$ be the Stein factoriztion of $u_n$. By generic smoothness, all but finitely many fibres of $w_n$ are smooth and connected, and hence irreducible. It follows that $\ddim \overline{\cup_C\Lambda_C}\leq \ddim B_n+\text{max}_{C}\ddim \Lambda_C\leq 1+(r-3)=r-2$. This proves the claim.

By Bertini, the pulled-back pencil $l_n$, of the  generic pencil in $|H|$ via $\iota_n$, has $m=L_n^2$ simple base points in $X_n$. Let $\epsilon_n\colon \widetilde{X_n}\to X_n$ be the blow-ups  over these simple base points and $v_n\colon \widetilde{X_n}\to\PP^1$ be the induced morphism. By construction, $v_n(\widetilde{C})=\PP^1$ and $v_n|_{E_i}\colon E_{i}\cong\PP^1$, where $\widetilde{C}$ is the strict transform of $C$ and the $E_{i}$ the exceptional curves with respect to $\epsilon_n$. Therefore, we obtain a morphism
\begin{equation*}
    h=(u_n\epsilon_n, v_n)\colon \widetilde{X_n}\to Y\coloneqq B\times\PP^1
\end{equation*}
which contracts no curve and hence is a finite morphism.

\textbf{Step 2. The intersection inequality}

Let $\xi_n\colon \widetilde{S_n}\to S_n$ be the blow up over the simple base points of $\pi_n^{\ast}l_n$ and $E$  be the sum of the $\xi_n$-exceptional curves. Since  $\pi_n$ is an isomorphism over $\text{Bs}(l_n)$,  the induced map $\widetilde{\pi_n}\colon \widetilde{S_n}\to \widetilde{X_n} $ is the minimal resolution.
\begin{displaymath}
\xymatrix{
\widetilde{S_n}\ar[r]_{\widetilde{\pi_n}}\ar[d]_{\xi_n}\ar@/^1pc/[rr]^{\widetilde{h}}&\widetilde{X_n}\ar[r]_{h}\ar[d]^{\epsilon_n}&Y \\
S_n\ar[r]_{\pi_n}&X_n&
}
\end{displaymath}
Let $\widetilde{h}=h\circ \widetilde{\pi_n}$ and $d=\deg h$. Since $\iota_n\epsilon_n$ is birational onto its image,  we have $D_h^2\le 0$ by Lemma~\ref{lem:birational-D2}. Using $c_2(Y)=4(1-b)<0$ and Proposition~\ref{prop:estimate-Phi-f}, we obtain
\begin{align}
0\leq\frac{2}{3}s(\widetilde{X_n})\leq \Phi(h)
&= K_{\widetilde{S}_n}^2 - c_2(\widetilde{S}_n) - K_{\widetilde{S}_n}\cdot \widetilde{h}^{\ast}K_B + d\,c_2(B)+D_h^2 \nonumber \\
&\le K_{\widetilde{S}_n}^2 - c_2(\widetilde{S}_n) - K_{\widetilde{S}_n}\cdot \widetilde{h}^{\ast}K_B.
\end{align}
It is clear that $\widetilde{h}^{\ast}K_Y=\xi_n^{\ast}\nu_n^{\ast}f^{\ast}K_B-2(\xi_n^{\ast}L_n-E)$,  $K_{\widetilde{S}_n}=\xi_n^{\ast}K_{S_n}+E$, and $E^2=-m$.  Since $\nu_n$ is \'etale of degree $n^{2q}$, we have
\begin{align*}
  K_{\widetilde{S}_n}\cdot \widetilde{h}^{\ast}K_B
&= n^{2q} K_S\cdot f^{\ast}K_B - 2(K_{S_n}\cdot L_n + m),\\
K_{\widetilde{S}_n}^2 - c_2(\widetilde{S}_n)
&= n^{2q}\big(K_S^2 - c_2(S)\big)-2m.
\end{align*}
Combining above three inequalities, we obtain that
\begin{equation*}
n^{2q}\big(K_S^2 - c_2(S) - K_S\cdot f^{\ast}K_B\big)+2K_{S_n}\cdot L_n\geq 0
\end{equation*}
Since $n^2 L_n\equiv \nu_n^{\ast}L$ and $K_{S_n}\cdot L_n=
n^{2q-2}K_S\cdot L$, equivalently we have
\begin{equation*}
K_S^2 - c_2(S)\geq K_S\cdot f^{\ast}K_B - \frac{2K_S\cdot L}{n^2}.
\end{equation*}
As $n\to\infty$,  we infer that
\begin{equation*}
  K_S^2\geq  6\chi(\cO_S)+2(b-1)(g-1).  
\end{equation*}

\textbf{Step 3. The equality case}

Since $K_S$ is nef and big and $F^2=0$, $K_S\cdot F>0$ by Hodge index theorem. Then $g=1+\frac{1}{2}K_S\cdot F\geq 2$. By Beauville's lemma (see \cite[Appendix]{Deb82}), we infer that $q\leq b+g$ and 
\begin{equation*}
    (b-1)(g-1)-(q-3)=(b-2)(g-2)+(b+g-q)\geq 0.
\end{equation*}
If $K_S^2=6\chi(\cO_S)+2(q-3)$, then $b=2$ or $g=2$, and $q=b+g$. Again by Beauville's lemma, $S$ is birational to $B\times F$. Since $S$ is minimal, $S\cong B\times F$, and the two genera are $2$ and $g-2$, as desired.
    
\end{proof}

\section{Surfaces without an irrational pencil}
In this section we prove that $K_S^2>6\chi+2q-6$ if $q\geq4$ and
$S$ has no fibration over a curve of genus at least two.
We argue by contradiction. Suppose that $K_S^2\leq6\chi+2q-6$.
With the notation of Section~4.1, put
\[
 W=\gamma(T),\qquad \Sigma=\overline{\im\,\mathcal G}
       \subset\Gr(2,V),
\]
and set $r=q-3$, $e=\deg\gamma$ and $d=\deg W$.
Recall that $W$ is a nondegenerate threefold in $\PP^{q-1}$.
By \eqref{ineq:basic}, we have
\begin{equation}\label{small}
                 d\geq r,\qquad ed=\delta_a\leq4r,\qquad e\leq4 .
\end{equation}

\subsection{Curve sections of the two images}
Let $k$ be the number of distinct lines parametrized by $\Sigma$ through a
general point of $W$, so $e=k\deg\mathcal G$. Let $g$ be the geometric
genus of a general curve section of $W$ in $\PP^r$.

Let $R\to\Sigma$ be a smooth resolution, $U\subset V\otimes\cO_R$
the tautological subbundle and $D=c_1(U^\vee)$ the Pl\"ucker class.
Let $\PP^N$ be the linear span of $\Sigma$ in the Pl\"ucker embedding.
By Castelnuovo--de Franchis, the kernel of
$\bigwedge^2 V^\vee\to H^0(S,K_S)$ contains no nonzero decomposable
element. Hence the corresponding projection is finite on
$\Gr(2,V^\vee)$, and
\begin{equation}\label{span}
             N\geq2q-4,\qquad D^2\geq N-1\geq2q-5
\end{equation}
(cf.\ \cite[Lemma~3.2]{MLP11}). Since $\PP_R(U)\to W$ has degree $k$, the bundle formula gives
\begin{equation}\label{order}
        kd=D^2- c_2(U^\vee)=c_2((V\otimes\cO_R)/U).
\end{equation}

\begin{lemma}\label{genus}
Let $p_D$ be the genus of a general member of $|D|$.
If $k=1$, then $p_D=g$. If $\mathcal G$ is birational, then
$p_D\geq q+3N-3$.
\end{lemma}
\begin{proof}
Two general linear forms give $U\to\cO_R^2$ of rank at least one
everywhere, as rank zero imposes four conditions. The inverse image
in $\PP_R(U)$ of the corresponding curve section of $W$ is smooth
and integral by Bertini applied twice. It maps isomorphically to the determinant
divisor in $|D|$ since the kernel there is a line bundle. For $k=1$
it is birational to the curve section, so $p_D=g$.

Suppose $\mathcal G$ is birational. Passing to a common resolution, we may
assume that $R$ dominates $S$. Then
the Pl\"ucker system is birational and comes from exterior products
of one-forms. Thus $K_R-D$ is effective. Moreover $R$ is non-ruled
and $|D|$ is birational. The argument of \cite[Proposition~3.10]{MLP11} works also for
$q=4$. For general $C\in|D|$, adjunction and Kawamata--Viehweg vanishing
give $\rk(H^0(R,K_R+D)\to H^0(C,K_C))=p_D-q$. Multiplying by a fixed
nonzero section of $K_R-D$ and restricting to $C$ gives
\[
 p_D-q\geq h^0(R,2D)-h^0(R,D)\geq3h^0(R,D)-6\geq3N-3,
\]
where the second inequality follows from \cite[Proposition~3.1]{Deb82}.
\end{proof}

\begin{lemma}\label{degree}
We have $e\ge3$.  Moreover, for a resolution $P$ of a general hyperplane section of $W$,
we have $p_g(P)=0$ and $g\le d-r\le r/3$.
\end{lemma}
\begin{proof}
 (1) If $e=1$, then $k=1$ and $\mathcal G$ is birational. Thus
$g=p_D\geq7q-15$ by Lemma~\ref{genus}. For $q=4$ we have $W=\PP^3$ and $g=0$, a contradiction.
For $q\geq6$, Castelnuovo's bound \cite{Har81} for $d\leq4r$ gives
$g\leq25$ if $r=3$ and $g\leq6r+6$ if $r\geq4$, again impossible.

For $e=1$ and $q=5$ the plane curve section has degree at most eight and genus
at least $20$. Thus $d=8$, $g\leq21$ and Lemma~\ref{genus} gives $N=6$.
Consider $Z=\Gr(2,V)\cap\PP^6$, where $\PP^6$ is the span of $\Sigma$.
Each nonzero alternating form annihilating this span has rank four,
as none is decomposable. Its kernel cannot contain a two-plane, so
the corresponding hyperplane is nowhere tangent to the Grassmannian.
Thus $Z$ and the intermediate linear sections are smooth of the
expected dimensions. By Lefschetz, $\Pic(Z)=\ZZ[H]$ for the hyperplane
class $H$, and $\Sigma\sim mH$ on $Z$. On $\Gr(2,5)$ we have
$\int H^6=5$ and $\int H^4c_2(U^\vee)=2$, using the same notation
for the universal bundle. The latter class is computed on $\Gr(2,4)$,
the zero locus of a general section of $U^\vee$. By \eqref{order},
$d=m(5-2)$, contradicting $d=8$.

(2) Now suppose   $e=2$.
Let $P\to H\cap W$ be a resolution and let $L$ be the pullback of the hyperplane section. Then $L^2=d$, and a general member of $|L|$ is a smooth curve of genus $g$. By adjunction, we have
\[
K_P\cdot L=2g-2-d.
\]
Moreover, since $H$ meets a general line $\gamma(\mathbb P(T_sS))$ in one point, $\gamma^{-1}(H)$ is birational to $S$. Thus $\gamma$ induces a rational map $S\bir P$ of degree $e$.

For $q\geq5$, we have $d\leq2r$ by \eqref{small}, so
$g\leq d-r$ for $d<2r$ and $g\leq r+1$ for $d=2r$, by Castelnuovo.
Thus $K_P\cdot L=2g-2-d\leq0$, so $p_g(P)\leq1$ since a moving
effective divisor intersects $L$ positively.   For $q=4$ we have
$p_g(P)=0$. On the other hand, the involution $\sigma$ induced by $S\bir P$ is regular on $S$ by minimality.
One eigenspace of $\sigma^*$ on $H^0(S,\Omega_S^1)$ contains a subspace $U$ of dimension three for $q\geq5$, or two for $q=4$.
Since $\dim U\leq3$, every element of $\bigwedge^2 U$ is decomposable, and the absence of an irrational pencil implies that the wedge map $\bigwedge^2 U\to H^0(S,K_S)$ is injective.
Its image consists of invariant forms, hence descends to $H^0(P,K_P)$ (cf.\ \cite[Lemma~2.1]{MLP11}).
Thus $p_g(P)\geq3$  for $q\geq5$, or $p_g(P)\geq1$ for $q=4$, a contradiction.

(3) Now $e\ge3$, so $d\le4r/3$. The same genus bound gives
$g\le d-r\le r/3$, also clear for $r=1$. Thus $K_P\cdot L<0$ and $p_g(P)=0$.
\end{proof}

\subsection{The trace of two-forms}
We now study   the number $k$ of distinct lines parametrized by $\Sigma$ through
a general point of $W$.

\begin{lemma}\label{tracelemma}
Either $k=1$, or $k=e=4$ and the four lines through a general point are coplanar.
\end{lemma}
\begin{proof}
A holomorphic two-form on a resolution of $W$ restricts to zero on
a general hyperplane section since $p_g(P)=0$. Hence it vanishes,
as the tangent planes of these sections at a general point are dense
in the Grassmannian of two-planes by the incidence correspondence.

For local inverses $\sigma_i$ of $\gamma$ near a general $z=[w]\in W$
put $a_i=ap\sigma_i$. For every invariant two-form $\omega$ on $A$, we have
\[
                          \sum_{i=1}^e a_i^*\omega=0.
\]
Indeed, on a general hyperplane section the sum is the trace for
$S\bir P$. Resolving this map and applying duality gives a regular
two-form on $P$, hence zero by Lemma~\ref{degree}. Varying the
hyperplane through a general $z$ gives a dense set of two-planes in
$T_zW$, proving the identity.

Using $w$ to identify $T_zW$ with a subspace of $V/\langle w\rangle$,
let $u_i\ne0$ be tangent to the $i$-th line and $\tilde u_i$ a lift.
The differential $da_i$ has image $\langle w,\tilde u_i\rangle$ and
kernel $\langle u_i\rangle$, since $p$ contracts the corresponding line.
For a volume form $\nu$ on $T_zW$ we therefore have
\[
 \bigwedge\nolimits^2 da_i=
 \lambda_i(w\wedge\tilde u_i)\otimes\iota_{u_i}\nu,\qquad
 \lambda_i\ne0.
\]
Both linear maps $u\mapsto w\wedge\tilde u$ and $u\mapsto\iota_u\nu$
are injective. The trace identity for all $\omega$ thus reads
\begin{equation}\label{trace}
                         \sum_i\lambda_i u_i\otimes u_i=0.
\end{equation}
Quadrics in $\PP(T_zW)$ separate three distinct points of a plane and also four
distinct points unless they are collinear. This excludes $k=3$ and proves the assertion for $k=4$.

If $k=2$, choose the same $u_i$ for branches on the same line.
The two distinct rank-one tensors $u_i\otimes u_i$ are independent,
so by \eqref{trace} the $\lambda_i$ sum to zero on each line. Since
$\lambda_i\ne0$ and $e\leq4$, each line accounts for two branches.
Thus $e=4$, $\deg\mathcal G=2$ and the trace vanishes on each pair.
The two branches lift the same local inverse of $\PP_R(U)\to W$, so their
projections to $S$ differ by the Gauss involution $\sigma$ on an open set.
Since each branch projects submersively to $S$, this gives
$\sigma^*a^*\omega=-a^*\omega$ for every invariant two-form $\omega$.
Two independent one-forms in the same eigenspace now have zero
exterior product, a contradiction.
\end{proof}

\begin{lemma}\label{four}
The case $k=4$ does not occur.
\end{lemma}
\begin{proof}
Here $e=4$, $\mathcal G$ is birational and $d=r$. The plane $\Pi_z$
spanned by the four lines of Lemma~\ref{tracelemma} depends rationally on
$z$, since permutations preserve the span.

Suppose first that $q\geq5$. Since $W$ has minimal degree, it is cut
out by quadrics \cite[Theorem~0.2]{EGHP06}. Each quadric containing
the four lines contains their plane, hence $\Pi_z\subset W$.
Put $\mathcal B=\overline{\{\Pi_z\}}$. Its incidence variety dominates $W$
with finite general fibre, since infinitely many planes through a
general point would fill the projective tangent space $\PP^3$ there.
This would give $W=\PP^3$. Hence $\dim \mathcal B=1$.
If $\rho\colon z\mapsto\Pi_z$ were nonconstant on a general line
$L$ of our family, then $\rho(L)$ would be dense in $\mathcal B$.
Since $L\subset\Pi_z$ for general $z\in L$, every plane in $\mathcal B$
would contain $L$. Varying $L$, we see that each of these planes
would contain $W$, a contradiction. Thus
$\rho\gamma$ is constant on a general fibre of $p$ and induces
$S\bir\mathcal B$. After resolution and Stein factorization the tangent
planes along a general fibre lie in a fixed three-space in $V$,
contrary to Lemma \ref{spanV} below.

Now suppose $q=4$. It follows that  $W=\PP^3$. Write $\Pi_{[x]}$ as $F(x,y)=0$, where
$F$ is bihomogeneous of bidegree $(m,1)$ with relatively prime coefficients
in $x$. Thus $F$ is irreducible and $F(x,x)=0$. On each of the four
lines through $[x]$, one has $F(x+ty,y)=0$ for general $[y]$ on that line.
Consequently the quadric
\[
 Q(x,y)=\left.\frac{d}{dt}F(x+ty,y)\right|_{t=0}
\]
contains four lines of $\Pi_{[x]}$, hence the whole plane. Thus $F$
divides $Q$, forcing $Q=0$ by degree in $x$. It follows that
$F(x+ty,y)=F(x,y)$ and hence $F(x+ty,x)=-tF(x,y)$. Comparing the
coefficient of $t^m$ rules out $m>1$. Since $F(x,x)=0$ also excludes
$m=0$, the form $F$ is alternating bilinear.

Every two-dimensional subspace of $V$ parametrized by $\Sigma$ is isotropic for $F$, which is
nondegenerate by Castelnuovo--de Franchis. Thus
$\Sigma\subset\operatorname{LG}(2,V)\subset\PP(\ker F)\simeq\PP^4$,
so $N=4$ by \eqref{span}. Moreover $(V\otimes\cO_R)/U\simeq U^\vee$.
Therefore $D^2=2kd=8$ by \eqref{order}. A general Plücker section
is a nondegenerate curve of degree eight in $\PP^3$. By Castelnuovo's bound we get
$p_D\le9$, contradicting  Lemma \ref{genus}.
\end{proof}

\begin{lemma}\label{spanV}
  Let $F$ be a general fibre of a fibration with connected fibres from a
smooth model of $S$ to a curve $B$ of genus $b\leq1$. Then
the translated tangent planes of $Y$ along $a(F)$ span $V$.
\end{lemma}

\begin{proof}
A one-form vanishing on $F$ vanishes on every smooth fibre by constancy of periods, and hence descends to $B$ by closedness and connectedness. The descended form is regular, as is seen on a multisection. Thus the translated tangent directions to $a(F)$ span $\ker(V\to T_0\operatorname{Jac}(B))$. If $b=1$, generic smoothness gives a transverse direction, so the translated tangent planes span $V$.
\end{proof}

\subsection{One line through a general point}
By Lemmas~\ref{tracelemma} and \ref{four}, we have  $k=1$,  $p_D=g$ and $\deg\mathcal G=e$.

\begin{lemma}\label{veronese}
We have $q=4$ and $\Sigma$ is a Veronese surface. Its lines in $\PP(V)$
are the secants and tangent lines of a twisted cubic.
\end{lemma}
\begin{proof}
Consider a dominant rational map $R\dashrightarrow B$ to a smooth curve. If the closure
$C$ of a general fibre is integral, then
\begin{equation}\label{c+2}
  q\le D\cdot C+2.
\end{equation}
Indeed, resolve $S\dashrightarrow R\dashrightarrow B$ and take the Stein factorization.
The base has genus at most one by hypothesis. A general fibre dominates $C$, since
$S\dashrightarrow R$ is generically finite. Thus the planes along $C$ span $V$ by Lemma \ref{spanV},
so $V^\vee$ injects into the sections of $U^\vee$ on the normalization of $C$. This bundle
is generated and has degree $D\cdot C$. A general section is nowhere zero, and the quotient
line bundle has at most $D\cdot C+1$ sections.

Suppose now that $q\ge5$. Contract all $(-1)$-curves orthogonal to $D$. The morphism to
$\Sigma$ descends, and we retain the notation $R,D$. Since $D$ descends, \eqref{c+2} still holds
by taking strict transforms of general fibres. We claim that $K_R+D$ is nef. Otherwise,
since $D$ is nef, the cone theorem \cite{KM98} gives a $K_R$-negative extremal ray on which
$K_R+D$ is negative. A birational contraction would contract a $(-1)$-curve $E$ with
$D\cdot E=0$, contrary to the choice of $R$. For a ruling, a general fibre $C$ would satisfy
$K_R\cdot C=-2$, so $D\cdot C\le1$. If the contraction is to a point, then $R=\PP^2$,
and a general member $C$ of a pencil of lines would satisfy $K_R\cdot C=-3$, so
$D\cdot C\le2$. The last two cases contradict \eqref{c+2}, since $q-2\ge3$.

Now $(K_R+D)\cdot D=2g-2$ gives $g\ge1$. By \eqref{span} and Lemma \ref{degree},
$D^2\ge2q-5\ge6g+1$, so $K_R\cdot D=2g-2-D^2<0$. Thus $R$ is birationally
ruled and $K_R^2\le9$. Since $D^2>2g-2$, restriction to a general member of $|D|$
and Riemann--Roch give $D^2\ge N+g-1\ge2q+g-5\ge7g+1$. Hence
$$
  0\le (K_R+D)^2=K_R^2+4g-4-D^2\le4-3g .
$$
It follows that $g=1$, so $q\ge6$ by Lemma \ref{degree}. Since $(K_R+D)\cdot D=0$ and $D^2>0$,
the index theorem gives $D\equiv-K_R$. Since $R$ is birationally ruled,
it carries a pencil whose general member $C$ is a smooth rational curve
with $C^2\leq1$. By adjunction $D\cdot C=-K_R\cdot C=2+C^2\leq3$.
But \eqref{c+2} gives $D\cdot C\ge q-2\ge4$, a contradiction.

Thus $q=4$, so $W=\PP^3$ and exactly one line of $\Sigma$ passes through a general point of $W$.
By \cite[Theorem~4.1]{DM07}, the lines are the secants of a twisted cubic or they all meet
a fixed line $\PP(U_0)$. The latter would put $\Sigma$ in the decomposable hyperplane defined
by $\bigwedge^2 U_0^\perp$, contrary to Section~5.1.
For the binary quadratic $P=a x^2+bxy+c y^2$, the annihilator of the corresponding secant
or tangent line is spanned by $xP$ and $yP$. Their Plücker minors
$a^2,ab,ac,b^2-ac,bc,c^2$ span the complete conics on $\operatorname{Sym}^2\PP^1$.
\end{proof}

\begin{proposition}\label{ordered}
If $q\geq4$ and $S$ has no fibration over a curve of genus at least
two, then $K_S^2>6\chi+2q-6$.
\end{proposition}
\begin{proof}
Suppose to the contrary that $K_S^2\leq 6\chi+2q-6$.
By Lemma~\ref{veronese}, $\Sigma\simeq\Sym^2\PP^1$.
To order the endpoints of the secants, we pull back the Gauss map
$\mathcal G$ along the natural double cover
$\PP^1\times\PP^1\to\Sym^2\PP^1$.
The degrees of the dominant components over $\PP^1\times\PP^1$
sum to $e\leq4$.

Let $S'$ be a smooth model of one of these components, $t,u$
the two coordinates and $a'\colon S'\to A$ the induced morphism.
 For $v(t)=(1,t,t^2,t^3)$ we have
\[
  da'=v(t)\alpha+v(u)\beta
\]
with rational one-forms $\alpha,\beta$. Neither vanishes identically
since $a'$ has generic rank two. As
$\det(v(t),v'(t),v(u),v'(u))=(t-u)^4\ne0$, closedness gives
$d\alpha=d\beta=dt\wedge\alpha=du\wedge\beta=0$.

Let $C_t,C_u$ be the Stein bases of $t,u$ after resolution. Writing
$\alpha=f\,dt$, we get $df\wedge dt=0$, so $f$ is algebraic over
$\mathbb{C}(t)$ and belongs to $\mathbb{C}(C_t)$. Similarly $\beta$ comes from $C_u$.
A general fibre of $S'\to C_u$ maps finitely onto $C_t$ by dominance
of $(t,u)$. On this fibre $da'$ is the pullback of $v(t)\alpha$.
Hence $v(t)\alpha$ is regular on $C_t$, since a pole persists under a finite pullback of
smooth curves. Its coordinates $\alpha,t\alpha,t^2\alpha,t^3\alpha$
are independent since $\alpha\ne0$ and $t$ is nonconstant.
The same holds on $C_u$, so both curves have genus at least four.

Both curves have degree at least two over $\PP^1$, so
$S'\to C_t\times C_u\to\PP^1\times\PP^1$ has degree at least four.
Thus $e=4$, the dominant component is unique, $S'\to C_t\times C_u$
is birational and both curves have degree two over $\PP^1$.
The transposition preserves this component, and the quotient
is birational to $S$. The transposition exchanges
the relative algebraic closures of $\mathbb{C}(t)$ and $\mathbb{C}(u)$, inducing inverse
isomorphisms of the two curves. Identifying them with $C$, we obtain the
ordinary exchange of factors.

Thus $S$ is birational to $C^{(2)}$ and $g(C)=q=4$. Since both
surfaces are minimal of general type, $S\simeq C^{(2)}$ by uniqueness
of the minimal model. Its invariants are $\chi=3$ and $K_S^2=21$ \cite[Example~4.3]{MPsym}, contradicting
$K_S^2\le6\chi+2q-6=20$.
\end{proof}

\section{The equality case for \texorpdfstring{$q=3$}{q=3} and the proof of Theorem~\ref{main}}\label{rdpsec}

If $q=3$ and $K_S^2=6\chi$, then $X$ has at most rational
double points by \eqref{ineq:basic}. To prove that $Y$ is normal, we show
that $\iota\colon X\to A$ is unramified. We first deduce from \eqref{ineq:convegent-sequence} and
Lemma~\ref{rank} below that $\dim\ker\dd\iota_x\leq1$ for any $x\in X$.

\subsection{The diagonal at rational double points}
Let $X$ be a normal projective surface with at most rational double
points and let $\pi\colon S\to X$ be its minimal resolution. Put
\[
 W_X=\Bl_{\Delta_X}(X\times X),\qquad
 p\colon E_X\to X,\qquad \xi=c_1(\cO_{E_X}(-E_X)),
\]
where $E_X$ is the exceptional divisor. By $T_xX$ we mean the Zariski
tangent space.

\begin{lemma}\label{rdp}
The variety $W_X$ is Cohen--Macaulay and the fibre of $p$ at $x$
is $\PP(T_xX)$. Moreover,
\[
       p_*\xi=1,\qquad p_*\xi^2=K_X,\qquad
                     p_*\xi^3=K_S^2-c_2(S).
\]
\end{lemma}
\begin{proof}
Embed $X$ in $\PP^n$. Since rational double points are hypersurface
singularities, this is a regular embedding. Let $N$ be its normal
bundle and put $T=T_{\PP^n}|_X$. On the bundle of lines $\PP_X(T)$
the zero scheme of the composite
\[
                 \cO_{\PP_X(T)}(-1)\longrightarrow p^*T
                                             \longrightarrow p^*N
\]
is $\Proj_X\Sym\Omega_X^1$, where $p$ also denotes the bundle
projection. Its fibres are projective lines over $X_{\reg}$ and
projective planes over the finitely many singular points. Thus it
has the expected dimension three. The section is regular and its
zero scheme is Cohen--Macaulay. It is integral, since it is a
projective bundle over $X_{\reg}$ and no component lies over $\Sing X$ by purity.

The surjection from the symmetric algebra of the conormal sheaf
of the diagonal to the associated graded algebra gives a closed
immersion $E_X\hookrightarrow\Proj_X\Sym\Omega_X^1$. It is an
isomorphism over $X_{\reg}$, hence everywhere by integrality.
Since $E_X$ is Cartier, $W_X$ is Cohen--Macaulay along $E_X$.
Off $E_X$ this follows from the same property of $X\times X$.

Applying the projective bundle formula to
$c_{n-2}(p^*N\otimes\cO_{\PP_X(T)}(1))$ gives
\[
       p_*(\xi^{1+i}\,{\cap [E_X]})=\left(\frac{c(N)}{c(T)}\right)_i\,{\cap [X]}
                               \quad(0\leq i\leq2).
\]
By adjunction $c_1(T-N)=-K_X$, and Riemann--Roch
\cite[Chs.~15, 18]{Fu98} gives $12\chi(\cO_X)=K_X^2+c_2(T-N)$.
Since $K_S=\pi^*K_X$ and $\chi(\cO_S)=\chi(\cO_X)$, Noether's
formula gives $c_2(T-N)=c_2(S)$.
\end{proof}

\begin{lemma}\label{rank}
Let $X$ be a normal projective surface with at most rational double
points and let $f\colon X\to\PP^2$ be finite. Put
$B_f=\{x\in X\mid\dim\ker\dd f_x\geq2\}$. Then
\[
                         \Phi(f)\geq\frac{\#B_f}{12}.
\]
\end{lemma}
\begin{proof}
We mark the finitely many points of $B_f$ (cf. the proof of \ Lemma~\ref{lem:residual-intersection}).
To separate second jets, we compose $f$ with a general morphism
$h\colon\PP^2\to\PP^2$ of sufficiently high degree.
Then $h$ is \'etale at every point of $f(B_f\cup\Sing X)$
and $f_0:=hf$ satisfies $\Phi(f_0)=\Phi(f)$ by Lemma~\ref{lem:residual-intersection}.
 We may assume that the ample
bundle $f_0^*\cO_{\PP^2}(1)$ separates second jets simultaneously
on $B_f\cup\Sing X$ and that sections vanishing to order three
there generate it elsewhere.

\step{1}{Reduction to local degree four at the marked points}
We vary the defining triple in the complete system, fixing its values
at the marked points. At each smooth marked point require the two
affine coordinates centred at its image to pull back to functions
of order at least two. At a singular marked point impose this only
on the second coordinate, chosen so that $f_0$ satisfies the condition.
These conditions are linear. A general such triple is base point free
by dimension and has rank two at unmarked singular points.

At a marked point the two initial forms are general of degrees
$(2,2)$ on the smooth tangent plane or $(1,2)$ on the quadric tangent
cone, possibly nonreduced. In the latter case the quadratic form
avoids the finite zero set of the linear form on the projectivized cone.
In either case the forms have no common projective zero,
hence form a regular sequence in the Cohen--Macaulay tangent cone
ring. Thus the associated graded ring of the local fibre is the
quotient by the initial forms. The Hilbert series gives length
$1\cdot2\cdot2$ or $2\cdot1\cdot2$, respectively. The local degree
is therefore four. For a very general member $g$ of the pencil joining
$f_0$ to this triple the same holds, and $\Phi(f)\geq\Phi(g)$ by
Lemma~\ref{lem:specialization}.

\step{2}{Computation of $\Phi(g)$ by residual intersection}
The diagonal of $\PP^2\times\PP^2$ is the zero scheme of the map
from the first tautological line to the second universal quotient. Pull the section
back to $W_X$ and divide by $E_X$. On $E_X$ the zero scheme has
fibres $\PP(\ker\dd g_x)$. On $X_{\reg}$ the rank-one locus has
dimension at most one by generic \'etaleness, and the rank-zero locus
is finite since $g$ contracts no curve. At each singular point
$\dim T_xX=3$ and $\dd g_x\ne0$. Hence the zero scheme meets $E_X$
in dimension at most one.
Off $E_X$ it is quasi-finite over the plane. Thus it has codimension
two, so the section is regular by Lemma~\ref{rdp}, and each surface component dominates the
plane with generic multiplicity one. On $E_X$ the bundle of the
divided section is $p^*g^*T_{\PP^2}\otimes\cO_{E_X}(1)$.

Resolve this residual surface, dominating $P_g$ and principalizing
the ideals of the images of the marked points. Let $\Gamma$ be the
pullback of $E_X$. Intersecting with $E_X$ and applying
Lemma~\ref{rdp} with $F=g\pi$ gives
\[
 -\Gamma^2= \xi\,c_2(p^*g^*T_{\PP^2}\otimes\cO_{E_X}(1))
          =K_S^2-c_2(S)-K_S\cdot F^*K_{\PP^2}+3\deg g .
\]
Since $\II_{\Delta_X}\cO_{W_X}=\cO_{W_X}(-E_X)$,
$\Gamma$ pushes forward to $D_g$ and  the orthogonality of the numerical
pull-back in Section~2 gives
$\Phi(g)=-(\Gamma-\widehat D_g)^2$.

\step{3}{Each marked point contributes at least $1/12$}
For each marked $x$ take $G_x$to be the part over $(x,x)$ of
the pullback of the exceptional line $L_x$ of $\Bl_{g(x)}\PP^2$.
Over the henselization at $g(x)$, the factor at $x$ has degree four.
Thus $G_x$ pushes forward to $4\cdot3L_x$ on the blow-up, by counting
ordered pairs of distinct sheets. Its support is the
full inverse image of $(x,x)$, so $G_x$ pushes forward to a positive
multiple of the line $\PP(\ker\dd g_x)$ on the residual surface.
Since $\cO_{E_X}(E_X)$ has degree $-1$ on this line, $\Gamma\cdot G_x\leq-1$.
Moreover $\widehat D_g\cdot G_x=0$ since $G_x$ is exceptional over $P_g$,
and $G_x^2=-4\cdot3=-12$.
The $G_x$ are disjoint, even if some marked points have the same
image. Orthogonal projection onto their span for the negative of
the exceptional intersection form gives
\[
    \Phi(f)\geq\Phi(g)\geq
      \sum_{x\in B_f}\frac{(\Gamma\cdot G_x)^2}{12}
                    \geq\frac{\#B_f}{12}.\qedhere
\]
\end{proof}

\subsection{A connected canonical divisor}
We return to the notation of Theorem~\ref{main}.
\begin{proposition}\label{unram}
If $q=3$ and $K_S^2=6\chi$, then $X$ is the canonical model of $S$ and
$\iota\colon X\to A$ is unramified.
\end{proposition}
\begin{proof}
By \eqref{ineq:basic}, $X$ has at most rational double points. Thus $K_S=\pi^*K_X$. The curves orthogonal
to $K_S$ are smooth rational $(-2)$-curves by the index theorem and
adjunction. Since $A$ contains no rational curves, these $(-2)$-curves
are contracted by $a$ and hence by $\pi$, as $\iota$ is finite. As $K_X^2=K_S^2>0$,
$K_X$ is ample by the
Nakai--Moishezon criterion and $X$ is the canonical model of $S$.

If $\dim\ker\dd\iota_x\geq2$ at some $x$, then all its $N_n$ lifts
to $X_n$ belong to $B_{f_n}$, since $[n]$ is \'etale and $f_n$
factors through $\iota_n$. Lemma~\ref{rank} gives
$1/12\leq\Phi(f_n)/N_n\leq3K_S\cdot L/n^2$ by \eqref{ineq:convegent-sequence} with $N_n=n^{2q}$, a
contradiction for $n\gg0$. Hence
\begin{equation}\label{lowrank}
 \rk\,\dd\iota_x\geq 1\quad(x\in X_{\reg}),\qquad
 \rk\,\dd\iota_x\geq 2\quad(x\in\Sing X).
\end{equation}
It remains to exclude a one-dimensional kernel.

\step{1}{A connected curve of tangent directions}
Consider the difference morphism $\dA\colon W_X\to A$ induced by
$(x,x')\mapsto\iota(x)-\iota(x')$. In a sufficiently ample embedding
of $A$ take two general hyperplane sections $H_1,H_2$ through the
origin. They meet in a smooth integral curve $B_0$ by Bertini.
Put $\ell=T_0B_0\subset V$. Let $Z$ be the intersection of the two
divisors $\dA^*H_i-E_X$ and put $C=Z\cap E_X$. By Lemma~\ref{rdp},
\[
       C_x=\PP\big(\ker(T_xX\xrightarrow{\dd\iota_x}
                                   V\longrightarrow V/\ell)\big).
\]
A general $\ell$ avoids the at most one-dimensional family of image
lines at smooth points of rank one and lies in none of the finitely
many image planes at singular points of rank two. By \eqref{lowrank}
every nonempty fibre is a point.

Take two invariant one-forms spanning $\ell^\perp$. The pullback
of their exterior product on $X_{\reg}$ extends to a section of
$\omega_X$ by normality and is nonzero by the dominance of $\mathcal G$ (see Section~4). Let
$D$ be its divisor. Over $X_{\reg}$ we have $p(C)=\supp D$ by the
description of $C_x$. Thus $\dim C\leq1$, since $\Sing X$ and the
fibres of $p|_C$ are finite. Since $C$ is cut out by two equations on the
Cohen--Macaulay threefold $E_X$, it is of pure dimension one.
Thus $p(C)=\supp D$ everywhere by taking closures.

Since $D$ is ample its support is connected. Otherwise its disjoint
parts would be orthogonal Cartier divisors of positive square,
contrary to the index theorem. Thus $C$ is connected, since $p|_C$
is proper with singleton fibres over $\supp D$. On $C_{\mathrm{red}}$ the differential of $\iota$ induces a map
$\cO_{E_X}(-1)|_{C_{\mathrm{red}}}\to\ell\otimes\cO_{C_{\mathrm{red}}}$
whose zero set is precisely $\bigcup_{x\in X}\PP(\ker\dd\iota_x)$.

\step{2}{Degree on each component}
Off $E_X$ the base locus of the residual system consists of distinct
pairs with the same image and has dimension at most one, since
$\iota$ is finite and birational onto its image. The two general
members therefore meet properly there. Their intersection on $E_X$
is the curve $C$. Hence $Z$ is a proper intersection and its fibre
over $0$ has dimension at most one. In particular every surface
component of $Z$ meeting $E_X$ dominates $B_0$.

As $\dA$ is constant on $E_X$, both residual divisors restrict to
the class $\xi$ on $E_X$. By Lemma~\ref{rdp},
\[
          -E_X^2\cdot[Z]={E_X}\xi^3=K_S^2-c_2(S)=0 .
\]
Write $[Z]=\sum_j m_j[Z_j]$. On a resolution of each $Z_j$ meeting
$E_X$ let $\Gamma_j$ be the pullback of $E_X$ and $F_j$ a general fibre
over $B_0$. Since $\Gamma_j$ is vertical, $\Gamma_j\cdot F_j=F_j^2=0$.
The index theorem gives $\Gamma_j^2\leq0$, with equality only if
$\Gamma_j\equiv\lambda_j F_j$. By projection $\sum_j m_j\Gamma_j^2
=E_X^2\cdot[Z]=0$. As $m_j>0$, equality holds for each $j$.
Each component $C_i$ of $C$ is dominated by a fibre curve $B$ on
one of these resolutions. Hence
$0=\Gamma_j\cdot B=-\deg(B\to C_i)\deg(\cO_{E_X}(1)|_{C_i})$.

\step{3}{The differential}
We now show that the map defined at the end of Step~1 is nowhere vanishing.
By Step~2, its pullback to the normalization of each $C_i$ is a
homomorphism between line bundles of degree zero, hence is either
identically zero or nowhere vanishing.

 It is nonzero somewhere.
Indeed the planes containing $\ell$ form a general line in
$\Gr(2,V)\simeq\PP^2$ and hence meet the Gauss image of $Y_{\reg}$.
Since the restrictions agree at the intersection points of the
components and $C$ is connected, the map is nowhere vanishing. Any nonzero vector
in $\ker\dd\iota_x$ would give a zero on $C$, proving the assertion.
\end{proof}

Now we prove our main result Theorem~\ref{main}.
\begin{proof}[Proof of Theorem~\ref{main}]
For $q\geq4$, Propositions~\ref{pro-4.3} and \ref{ordered} give
the inequality, with equality only in case (ii). Conversely, in (ii)
we have $\chi=q-3$ and $K_S^2=8\chi=6\chi+2q-6$.

Suppose now that $q=3$. Then $K_S^2\geq6\chi$ by \eqref{ineq:basic}.
Assume that equality holds.
By Proposition~\ref{unram} and the stabilizer criterion in Section~4, $\iota$ is unramified
and $Y$ is ample.
Hence $Y+B=A$ for every positive-dimensional abelian subvariety
$B$ of $A$, so $Y$ is geometrically nondegenerate. Since $X$ is
normal and $2\dim Y>\dim A$, it follows from \cite[Proposition~4.1]{Deb95}
that $\iota$ factors as an embedding $j\colon X\hookrightarrow A'$ followed
by an isogeny $u\colon A'\to A$. By the universal property of $A$,
$j\pi=va+b$ for a homomorphism $v\colon A\to A'$ and $b\in A'$. Since $uj\pi=a$,
we get $uv=\id_A$. Thus $v$
is surjective by dimension and $u$ is an isomorphism. Hence $Y=X$
is the canonical model of $S$.

Conversely, suppose that $q=3$ and $Y$ is normal with at most rational
double points. Adjunction on $A$ and Riemann--Roch give
\[
          K_S^2=K_Y^2=Y^3,\qquad
          \chi(\cO_S)=\chi(\cO_Y)=-\chi(\cO_A(-Y))=Y^3/6 .
\qedhere
\]
\end{proof}

\section*{Acknowledgments}

 This work  is supported by NSFC (No. 12601081 and 12501056) and Nankai Zhide Foundation.

\section*{Use of AI}
The authors used AI to help refine some of their ideas,
to work out certain details of the proofs, to check calculations
and to improve the English exposition. The authors independently
verified the mathematical arguments and take full responsibility
for the final manuscript.

\bibliographystyle{alpha}
\bibliography{ref}
\end{document}